\documentclass[11pt]{amsart}
\usepackage{amscd,amsmath,amssymb,amsfonts,verbatim}
\usepackage[cmtip, all]{xy}
\usepackage{comment}
\usepackage{tikz-cd}
\usepackage{hyperref} 
\usepackage{lmodern}
\usepackage{blindtext}
\usepackage{tikz}
\usepackage{tikz-cd}
\usetikzlibrary{%
  matrix,%
  calc,%
  arrows%
}

\newtheorem{thm}{Theorem}[section]
\newtheorem{prop}[thm]{Proposition}
\newtheorem{lem}[thm]{Lemma}
\newtheorem{cor}[thm]{Corollary}

\theoremstyle{definition}

\newtheorem{defn}[thm]{Definition}
\newtheorem{remk}[thm]{Remark}
\newtheorem{remks}[thm]{Remarks}

\newtheorem{exm}[thm]{Example}
\newtheorem{exms}[thm]{Examples}
\newtheorem{notat}[thm]{Notation}
\numberwithin{equation}{section}
\numberwithin{equation}{section}

{\hfill$\square$\end{defn}}
\newenvironment{rem}{\begin{remk}}%
{\hfill$\square$\end{remk}}
{\hfill$\square$\end{remks}}
{\hfill$\square$\end{exm}}
{\hfill$\square$\end{exms}}
{\hfill$\square$\end{notat}}

\newcommand{\C}{{\mathbb C}}

\newcommand{\R}{{\mathbb R}}

\newcommand{\Z}{{\mathbb Z}}

\newcommand{\fa}{{\mathfrak a}}

\newcommand{\cl}{{\rm cl}}

\newcommand{\Pic}{{\rm Pic}}

\newcommand{\Spec}{{\rm Spec}}

\newcommand{\id}{{\operatorname{id}}}

\newcommand{\ds}{{/\kern-3pt/}}

\newcommand{\tuborg}{\left\{\begin{array}{ll}}
\newcommand{\sluttuborg}{\end{array}\right.}

\newcommand{\BQ}{\mbox{$\mathbb Q$}}

\newcommand{\CI}{\mbox{$\mathcal I$}}

	\newcommand{\p}{\mbox{$\mathfrak p$}}

\newcommand {\IIm}{{\rm Im }}

\newcommand {\U}{{\rm U}}

\newcommand {\PQF}{{\rm PQF}}
\newcommand {\QF}{{\rm QF}}

\newcounter{elno}

\newcounter{elno-abc}   

\newcounter{elno-abc-prime}

\begin{document}
\title{Subintegrality and ideal class groups of graded integral domains}
\author{Md Abu Raihan and Husney Parvez Sarwar}

\address{(Md Abu Raihan) Department  of Mathematics, Indian  Institute of Technology Kharagpur, Kharagpur 721302, West Bengal, India}
\email{aburaihan908@gmail.com}

\address{(Husney Parvez Sarwar) Department  of Mathematics, Indian  Institute of Technology Kharagpur, Kharagpur 721302, West Bengal, India}
\email{mathparvez@gmail.com; parvez@maths.iitkgp.ac.in}

\dedicatory{}
  


\maketitle

\begin{quote}\emph{Abstract.} 
{\small
Motivated by the works of Anderson on the Picard group of graded rings, we study $\CI(A,B)$, the group of invertible $A$-submodules of $B$, where $A \subset B$ is a graded ring extension. Following the definition of \emph{almost seminormality} of Anderson, we define \emph{almost subintegrality} for a graded ring extension. Then we prove that, when $A \subset B$ is an extension of positively graded integral domains, $A$ is almost subintegrally closed in $B$ if and only if the natural map $\CI(A_0,B_0)\rightarrow\CI(A,B)$ is an isomorphism. We also investigate the case when an extension is not subintegrally closed. As an application, we provide an equivalent criterion characterizing when an extension of Rees rings is almost subintegrally closed.
}
\end{quote}
\setcounter{tocdepth}{1}
\tableofcontents

\section{Introduction}
In this paper, we investigate how far the theories of Anderson \cite{An81}, \cite{An82} can be extended in the relative setting for extensions of positively graded integral domains.
Given a ring extension $A \subset B$, the group $\mathcal{I}(A,B)$ is defined as the group of invertible $A$-submodules of $B$. The connections between the group $\CI(A, B)$ and subintegral extensions, as well as broader aspects of subintegrality, have been extensively studied by Roberts and Singh in \cite{Roberts and Singh}.
\par
We now explore certain homotopy-theoretic properties of the group $\mathcal{I}(A, B)$. Sadhu and Singh~\cite{Sadhu and Singh} proved that a ring $A$ is subintegrally closed in $B$ if and only if $\mathcal{I}(A, B) \cong \mathcal{I}(A[X], B[X])$. Building on the work of Sadhu--Singh \cite{Sadhu and Singh}, Sarwar \cite{Sarwar} further extended these ideas with the following result. Let $A\subset B$ be an extension of rings, and let $M \subset N$ be an extension of positive monoids. Suppose $N$ is affine. Then $A[M]$ is subintegrally closed in $B[N]$ if and only if $\mathcal{I}(A, B) \cong \mathcal{I}(A[M], B[N])$. Further results on monoid algebras over not necessarily positive monoids are obtained by the authors in \cite{RaSa26}.
\par
We now recall several of Anderson's results from \cite{An81} and \cite{An82} pertaining to graded rings. Let $A = A_0 \oplus A_1 \oplus \cdots$ be a positively graded integral domain with integral closure $\bar{A} = \bar{A}_0 \oplus\bar{A}_1 \oplus \cdots$ (see Definition~\ref{Defn_SIC_Graded}). In \cite[Theorem~2]{An81}, Anderson proved that $A$ is seminormal if and only if every homogeneous element $x \in \bar{A}$ satisfying $x^2, x^3 \in A$ necessarily lies in $A$. Inspired by this result, we formulate a homogeneous version of the criterion for subintegral closedness for an extension of graded integral domains as follows.
\begin{thm}[cf.~Theorem~\ref{Thm_SIC_Criterio}]\label{Thm_SIC_Criterio_Intro}
    Let $A=A_0\oplus A_1\oplus\cdots$ and $B=B_0\oplus B_1\oplus\cdots$ be two positively graded integral domains with $A\subset B$ and $A_i\subset B_i$, $\forall i\geq 0$. Then the following statements are equivalent.
    \begin{enumerate}
        \item 
        $A$ is subintegrally closed in $B$.
        \item 
        For each homogeneous $x\in B$, if $x^2,x^3\in A$, then $x\in A$.
    \end{enumerate}
\end{thm}
In \cite[Theorem~3]{An81}, Anderson showed that a graded integral domain $A$ is seminormal if and only if $A_0$ is seminormal and the natural map $\Pic(A_0) \to \Pic(A)$ is an isomorphism. Motivated by this result of Anderson, and using Theorem~\ref{Thm_SIC_Criterio_Intro} we establish the following result.
\begin{thm}[cf.~Theorem~\ref{Thm_Iso_SIC}]\label{Thm_Iso_SIC_Intro}
    Let $A=A_0\oplus A_1\oplus\cdots$ and $B=B_0\oplus B_1\oplus\cdots$ be two positively graded integral domains with $A\subset B$ and $A_i\subset B_i$, $\forall i\geq 0$. Then the following statements are equivalent.
    \begin{enumerate}
        \item 
        $A$ is subintegrally closed in $B$.
        \item 
         $A_0$ is subintegrally closed in $B_0$ and the natural map $ \CI(A_{0}, B_{0})\rightarrow \CI(A,B)$ is an isomorphism.
    \end{enumerate}
\end{thm}

The following is an interesting corollary of the above Theorem~\ref{Thm_Iso_SIC_Intro}. 
\begin{cor}[cf.~Corollary~\ref{Cor_Equi_Trivality}]\label{Cor_Equi_Trivality_Intro}
    Let $A=A_0\oplus A_1\oplus\cdots$ and $B=B_0\oplus B_1\oplus\cdots$ be two positively graded integral domains with $A\subset B$, $A_i\subset B_i$, $\forall i\geq 0$, and $A_0=B_0=k$ a field. Then the following conditions are equivalent.
    \begin{enumerate}
        \item 
        $A$ is subintegrally closed in $B$.
        \item 
        $\CI(A,B)=(1)$.
        \item 
        $\CI(A[X], B[X])=(1)$.
    \end{enumerate}
\end{cor}
In above Corollary~\ref{Cor_Equi_Trivality_Intro}, the $\mathbb{N}$-grading hypothesis on that $A \subset B$ cannot be replaced by a $\mathbb{Z}$-grading (see Example~\ref{Ex_Z_grading}).

\par
Anderson \cite[Theorem~1]{An82} established that the natural map $\Pic(A_0) \to \Pic(A)$ is an isomorphism if and only if $A$ is almost seminormal. Motivated by this result, we prove a related theorem that connects the group $\CI(A, B)$ with the property of $A$ being almost subintegrally closed in $B$ (see Definition~\ref{Defn_ASIC_Graded}), as follows.
\begin{thm}[cf.~Theorem~\ref{Thm_Iso_ASIC}]\label{Thm_Iso_ASIC_Intro}
     Let $A=A_0\oplus A_1\oplus\cdots$ and $B=B_0\oplus B_1\oplus\cdots$ be two positively graded integral domains with $A\subset B$ and $A_i\subset B_i$, $\forall i\geq 0$. Then the following statements are equivalent.
    \begin{enumerate}
        \item 
        $A$ is almost subintegrally closed in $B$.
        \item 
         The natural map  $\CI(A_{0}, B_{0})\rightarrow \CI(A,B)$ is an isomorphism.
    \end{enumerate}
\end{thm}
In \cite[Theorem~2.6]{Sadhu and Singh}, Sadhu and Singh studied the relationship between the groups $\CI(A,B)$ and $\CI(A[X],B[X])$ in the case when $A$ is not subintegrally closed in $B$. Extending their approach, we use Theorem~\ref{Thm_Iso_SIC_Intro} to generalize their result to the setting of extensions of graded integral domains.
\begin{thm}[cf.~Theorem~\ref{Thm_General Case_1}]\label{Thm_General Case_1_Intro}
   Let $A=A_0\oplus A_1\oplus\cdots$ and $B=B_0\oplus B_1\oplus\cdots$ be two positively graded integral domains with $A\subset B$ and $A_i\subset B_i$, $\forall i\geq 0$. By Proposition~\ref{Prop_SIC_closure_graded} the subintegral closure of $A$ in $B$ is given by $C={}_B^+A= \bigoplus_{i\geq 0}C_i, \ \text{with} \ C_i=C\cap B_i, \ C_0={}_{B_0}^+A_0.$
    Then,
    \begin{enumerate}
        \item 
  there exists a commutative diagram
\begin{center}
\begin{tikzcd}
1 \arrow[r] & \CI(A_0,{}_{B_0}^+A_0) \arrow[r, " "] \arrow[d, "{\CI(i)}"'] & \CI(A_0,B_0) \arrow[r, "{\varphi}"] \arrow[d, "{\CI(j)}"'] & \CI({}_{B_0}^+A_0,B_0) \arrow[r] \arrow[d, "\cong" , "\CI(l)" '] & 1 \\
1 \arrow[r] & \CI(A,{}_B^+A) \arrow[r]                                    & \CI(A,B) \arrow[r, "{\varphi '}"]                                      & \CI({}_B^+A, B) \arrow[r]                               & 1,
\end{tikzcd}
\end{center}
with exact rows and $\CI(l)$ is an isomorphism, where maps $\CI(i)$, $\CI(j)$, and $\CI(l)$ are induced by the inclusions $(A_0,{}_{B_0}^+A_0)\hookrightarrow (A,{}_B^+A)$, $(A_0,B_0)\hookrightarrow (A,B)$, and $({}_{B_0}^+A_0,B_0)\hookrightarrow ({}_B^+A,B)$ respectively. We denote $\varphi= \varphi(A_0,{}_{B_0}^+A_0,B_0)$ and $\varphi' =\varphi(A,{}_B^+A,B)$ as defined above.
 
   \item 
   If $\BQ\subset A$, then $\CI(A,{}_B^+A)\cong\CI(A_0,{}_{B_{0}}^+A_0) \bigoplus_{i\geq 1}\frac{C_i}{A_i}$ as abelian groups.
    \end{enumerate}
\end{thm}

\par
In Section~\ref{Appl}, as an application, we present an equivalent criterion stated in Theorem~\ref{Thm_Equi_Rees}—for when an extension of Rees rings is almost subintegrally closed. Building on this result, we establish the following theorem.
\begin{thm}[cf.~Theorem~\ref{Thm_Rees_Iso}]\label{Thm_Rees_Iso_Intro}
     Let $A\subset B$ be an extension of integral domains and $\fa$ an invertible $A$-submodule of $B$. Then the following statements are equivalent.

    \begin{enumerate}
        \item 
        $A$ is subintegrally closed in $B$.
        \item 
       The natural map $\CI(A,B)\rightarrow \CI(A[\mathfrak{a}t], B[\mathfrak{a}t])$ is an isomorphism.
    \end{enumerate}
\end{thm}

\section{Definitions and basic results}
In this section, we introduce the key definitions and review the ring‑theoretic concepts and important results that will be used in this paper. Throughout the paper, we consider that all rings are commutative with unity.

\begin{defn}\label{Defn_Ring_Extn}
\begin{enumerate}

   
   \item \label{RingExtn:Item1}
     Let $A$ be a commutative ring,  $\U(A)$ denotes the group of units of $A$. The \emph{Picard group}, denoted by $\Pic(A)$, is the group of isomorphism classes of projective $A$-modules of rank $1$ with $\otimes_A$ as the group operation.
  For a ring homomorphism $f: A\rightarrow B$, we have a morphism of abelian groups $\U(f) : \U(A)\rightarrow \U(B)$ defined as $\U(f)(a) = f(a)$ and $\Pic(f): \Pic(A) \rightarrow \Pic(B)$ defined as $\Pic(f)([P]):=[P\otimes_{A}B]$, where $[P]\in \Pic(A)$. It is easily checked that $\U$, $\Pic$ are  functors from the category of rings to the category of abelian groups.

  \item  \label{RingExtn:Item2}
  Let $A\subset B$ be an extension of rings. The set of all $A$-submodules of $B$ is a commutative monoid under multiplication, with the identity $A$. Let  $\CI(A, B)$ denote the group of invertible elements of the monoid. The elements of the group  $\CI(A, B)$ are called \emph{invertible $A$-submodules of $B$}.

    \item \label{RingExtn:Item3}
Let $A \subset B$ be an extension of commutative rings such that $B$ is integral over $A$. In \cite{Traverso1970}, Traverso introduced the \emph{subintegral closure} of $A$ in $B$, defined by
\[
  _B^+A=\left\{ b\in B \ | \ \forall \p \in\Spec(A), \ b_{\p}\in A_{\p}+ J(B_{\p})\right\},
  \]
 where $J(B_{\p})$ is the Jacobson radical of the ring $B_{\p}$. The subintegral closure ${}_B^+A$ has a description as the union of the intermediate rings obtained from $A$ by finite chains of elementary subintegral extensions inside $B$ (e.g. see \cite[Section~5]{Swan1980}).
 It is also evident from \cite[Section~1]{Traverso1970} that ${}_B^+A$ is the largest
subintegral extension of $A$ contained in $B$.
 Sometimes we denote the subintegral closure of $A$ in $B$ by $^+\!\!A$ if there is no confusion.
 If $A=_B^+\!\!A$, then $A$ is \emph{subintegrally closed} in $B$. If $B=_B^+\!\!A$, then the extension $A\subset B$ is \emph{subintegral}.

  If we consider $B=\PQF(A)$, the total quotient ring of a reduced ring $A$, then $_B^+A$ is called \emph{seminormalization} of $A$ and in this case we denote it by $^+\!\!A$.
  (the total quotient ring has a description $\PQF(A):= \prod_{\mathfrak{p}}\QF(A/\mathfrak{p})$, where $\p$ runs through the minimal prime ideals of $A$ and $\QF(A/\mathfrak{p})$ is the quotient field of $A/\mathfrak{p}$ (see \cite[Corollary~3.6]{Swan1980})).
 In this context, $A$ is called \emph{seminormal} if it is reduced and satisfies ${^+}A = A$. 
\par
 In \cite{Swan1980}, Swan's version an extension of rings $A \subset B$ to be \emph{subintegral} if $B$ is integral over $A$, the associated map $\Spec(B)\longrightarrow \Spec(A)$ is a bijection and $Q\in \Spec(B)$, $k(A\cap Q)\cong k(Q)$, where $k(Q) = B_Q/QB_Q$, $k(P)=A_P/PA_P$ for $P\in \Spec(A)$. The equivalence of these two definitions can be found in \cite[Section~2]{Swan1980}.
 \par
 An extension $A\subset B$ of rings is called \emph{elementary subintegral} if $B = A[b]$ for some $b\in B$ with $b^{2}, b^{3}\in A$. If $B$ is a filtered union of subrings which can be obtained from $A$ by a finite succession of elementary subintegral extensions, then the extension $A\subset B$ is subintegral (for a proof, see Section $2$ of \cite{Swan1980}). As shown in \cite[Section~2]{Swan1980}, $A$ is subintegrally closed in $B$ if and only if, for every $b \in B$ such that $b^2, b^3 \in A$, it follows that $b \in A$. An element $b\in B$ is said to be  subintegral over $A$ if $A\subset A[b]$ is  subintegral extension (see \cite{Singh1996}, page $117$).
 \par
 Throughout the paper, we shall employ these equivalent definitions whenever  appropriate, opting for the formulation that is most conducive to the context of the given argument or proof. 
    
     \item \label{RingExtn:Item5}
    (Category of ring extensions) The category of ring extensions is a category in which objects are ring extension $A\subset B$. A morphism between two ring extensions $A \subset B$ and $C \subset D$ is a ring homomorphism $f: B \longrightarrow D$ which restricts to a ring homomorphism $f_{\mid A}: A \longrightarrow C$ (sometimes we may abuse notation by using $f$ instead of $f_{\mid A}$ ). Compositions are the composition of ring homomorphisms. We shall denote this category by $\mathrm{Ring_{ext}}$.
 Let $A\subset B$,  $C\subset D$ be ring extensions and $p: (A\subset B)\longrightarrow (C\subset D)$ be a morphism of ring extensions. We define $\CI(p): \CI(A,B)\longrightarrow \CI(C,D)$ as $\CI(p)(M):= Cp(M)$ which is a $C$-module generated by $p(M)$.
  Note that $\mathcal{I}$ is a functor from $\mathrm{Ring_{ext}}$ to the category of abelian groups (see \cite[Definition $2.1$]{Roberts and Singh}).
 
  \item  \label{RingExtn:Item8}
  (Split surjective morphisms)
  A morphism $q_1: (A_1\subset B_1)\longrightarrow (A_2\subset B_2)$ of ring extensions is said to be a \emph{split surjection} if there exists $q'_1: B_2\longrightarrow B_1$ such that $q_1\circ q'_1=\id_{B_2}$ and the restriction $q'_{{1}_{|A_2}}: A_2\longrightarrow A_1$ such that $q_{{1}_{|A_1}}\circ q'_{{1}_{|A_2}} =\id_{A_2}$.
  
  \begin{exm}
  \label{examplesplitsurjection}
      Let $A\subset B$ be a ring extension. Define $A_1:=A[Y]$, $B_1:= B[Y]$, $A_2:= A$ and $B_2:= B$. The morphism $q_1: (A[Y]\subset B[Y])\longrightarrow (A\subset B)$ of ring extensions defined by 
      $q_1(Y)=0$ is a split surjective morphism in the category of ring extension because $q\circ i = \id_{(A, B)}$, where the inclusion $i:  (A\subset B)\longrightarrow (A[Y]\subset B[Y])$ is defined by $b\mapsto b$. 
  \end{exm}

 \end{enumerate}
\end{defn}

\begin{defn}(Milnor square in the category of rings.)
The following Cartesian square of rings

\[
 \xymatrix{
  A \ar@{->}[r]^{p_1}\ar@{->}[d]^{p_2} & A_1  \ar@{->}[d]^{q_1}\\
   A_2 \ar@{->}[r]^{q_2} & A_3
   }
\]
is called a \emph{Milnor square} if $q_1$ is a surjective ring homomorphism. For details, see page $14$ of \cite{CW2011}.

\end{defn}

Recall that morphisms in the category of ring extensions are defined in Definition \ref{Defn_Ring_Extn}(\ref{RingExtn:Item5}).
\begin{defn}(Milnor square in the category of ring extensions)\label{Mil_Sqr_Ring_Ext}
 Let $A\subset B$, $A_1\subset B_1$, $A_2\subset B_2$ and $A_3\subset B_3$ be ring extensions
 such that the following squares  
\begin{equation}\label{eqn:AB_G}
\xymatrix{
 B\ar@{->}[r]^{p_1}          
     \ar@{->}[d]^{p_2}
&B_1 
     \ar@{->}[d]^{q_1}       && A\ar@{->}[r]^{p_{{1}_{|A}}}\ar@{->}[d]^{p_{{2}_{|A}}} & A_1 \ar@{->}[d]^{q_{{1}_{|A_1}}}
\\
B_2 \ar@{->}[r]^{q_2}
     &B_3                && A_2\ar@{->}[r]^{q_{{2}_{|A_2}}} & A_3 
}
\end{equation}
are Milnor squares, where the notation $f_{|A}$ means the restriction of $f$ to $A$ and the maps $p_1$, $p_2$, $q_1$, $q_2$ are morphisms in the category of ring extensions.

Then we call the following square 
\[
 \xymatrix{
  A\subset B\ar@{->}[r]^{p_1}\ar@{->}[d]^{p_2} & A_1\subset B_1 \ar@{->}[d]^{q_1}\\
   A_2\subset B_2\ar@{->}[r]^{q_2} & A_3\subset B_3
   }
\]
 a \emph{Milnor square in the category of ring extensions}. 
\end{defn}

\begin{lem} \cite[Lemma 4.8]{RRS}
\label{7l1_G}
Let the following commutative diagram 
\begin{center}
\begin{tikzcd}
A\subset B \arrow[d, "p_2"] \arrow[r, "p_1"] & A_1\subset B_1 \arrow[d, "q_1"] \\
A_2\subset B_2 \arrow[r, "q_2"]              & A_3\subset B_3                 
\end{tikzcd}
\end{center}
be a Milnor square in the category of ring extensions, where $p_1$, $p_2$, $q_1$, $q_2$ are morphisms in the category of ring extensions and $q_1$ is a split surjective morphism. Then we have the following exact sequence of abelian groups
\begin{equation}
\label{3term exact seq_G}
      \begin{tikzcd}
     1\arrow{r}& \mathcal{I}(A,B)\arrow{r}{\varphi}& \mathcal{I}(A_{1},B_{1})\oplus \mathcal{I}(A_{2}, B_{2})\arrow{r}{\psi} & \mathcal{I}(A_{3}, B_{3}) \arrow{r}{} & 1
     \end{tikzcd},
     \end{equation}
    where $\varphi(M)= (\CI(p_1)(M), \CI(p_2)(M)) = 
    (p_1(M)A_1,p_2(M)A_2)$, 
    $\psi(M_1,M_2)= \CI(q_1)(M_1)(\CI(q_2)(M_2))^{-1}$, $M \in \CI(A,B)$, $M_1 \in \CI(A_1,B_1)$, and $M_2 \in \CI(A_2,B_2)$.
\end{lem}

The relationship between the group of units, Picard group, and the group of invertible modules is given by the following exact sequence.
\begin{thm}\cite[Theorem $2.4$]{Roberts and Singh}
\label{Roberts_Sq}
Let $A\subset B$ be an extension of rings. Then there exists a functorial exact sequence
{\small
\[\xymatrix{ 1 \ar@{->}[r] &\U(A) \ar@{->}[r]^{i} &\U(B) \ar@{->}[r]^{\theta} &\CI(A,B) \ar@{->}[r]^{\cl}
&\Pic(A)\ar@{->}[r]^{j} &\Pic(B)
}
\]
}
of abelian groups, where $i$ is an inclusion, $\theta(b) = Ab$, $\cl(I)$ is the class $[I]$ in $\Pic(A)$ and $j([I]) = [I\otimes_{A}B]$.
\end{thm}
We record the following lemma of Sarwar, which we use later.
\begin{lem}\cite[Lemma~3.1]{Sarwar}\label{lem:Sa_3.1}
Let $A=A_0\oplus A_1\oplus\cdots$ and $B=B_0\oplus B_1\oplus\cdots$ be two positively graded rings with $A\subset B$ and $A_i\subset B_i$ for all $i\geq 0$. If the canonical map $\CI(A,B)\longrightarrow \CI(A[X],B[X])$
is an isomorphism, then the canonical map $\CI(A_0,B_0)\longrightarrow \CI(A,B)$
is an isomorphism.
\end{lem}

\section{Subintegrally closed ring extensions}
The following result brings together key ideas from  \cite[Lemma~1.3]{Traverso1970} and \cite[Theorem~1]{Rush1980}, interpreted within the context of ring extensions.
\begin{thm}\label{Thm_SIC_Equi}
    Let $A\subset B$ be an extension of rings. Then the following conditions are equivalent.
    \begin{enumerate}
        \item 
        $A$ is subintegrally closed in $B$.
        \item 
        For each $x\in B$, the conductor ideal of $A$ in $A[x]$ is a radical ideal in $A[x]$.
        \item 
         For each $x\in B$ such that $x^n\in A$ for all sufficiently large $n$, then $x\in A$.
         \item 
         If $x\in B$ and $x^2,x^3\in A$, then $x\in A$.
    \end{enumerate}
\end{thm}
\begin{proof}
$(1)\Rightarrow (2)$ For each $x\in B$, consider the extension $A\subset A[x]\subset B$. Since by assumption $A$ is subintegrally closed in $B$, by discussion just after \cite[Corollary~2.7]{Swan1980} $A$ is subintegrally closed in $A[x]$. Then by \cite[Lemma 1.3]{Traverso1970} the conductor ideal of $A$ in $A[x]$ is a radical ideal in $A[x]$.
\par
$(2)\Rightarrow (3)$ 
Let $x\in B$ such that $x^n\in A$ for all sufficiently large $n$. We will prove $x\in A$. Note that $x^nA[x]\subset A$. Then $x^n$ is in the conductor ideal $\fa$ of $A$ in $A[x]$, which is by assumption radical ideal in $A[x]$. Hence $x\in \fa\subset A$.

\par
$(3)\Rightarrow (4)$ Follows from \cite[Theorem 1]{Rush1980}.
\par
$(4)\Rightarrow (1)$ Follows from \cite[Theorem 1]{Rush1980}.
\end{proof}

The following definition is inspired by the notion of a \emph{minimal counterexample}, as introduced in the context of extensions of polynomial rings in \cite{BCM79}. We adapt this concept to the setting of graded ring extensions. 
\begin{defn}\label{Def_Counter_Exm}
Let $A = A_0\oplus A_1\oplus\cdots$ and $B = B_0\oplus B_1\oplus\cdots$ be two
positively graded integral domains such that $A\subset B$ and $A_i\subset B_i$
for all $i\ge 0$.

We define a \emph{counterexample} to be an element $b\in B$ satisfying
$b^2,b^3\in A$ but $b\notin A$. For $0\ne b\in B$, write
\[
b = b_{i(1)}+b_{i(2)}+\cdots+b_{i(m)}, \qquad 0\ne b_{i(j)}\in B_{i(j)},
\quad i(1)<i(2)<\cdots<i(m),
\]
for its nonzero homogeneous components, and define $\ell(b):=m$ (the length of a counterexample) and define $p(b):=k$, where $b_{i(1)},\ldots,b_{i(k-1)}\in A$ but $b_{i(k)}\notin A$. Note that $p(b)$ exists because $b\notin A$.

A \emph{minimal counterexample} is a counterexample
$b=b_{i(1)}+\cdots+b_{i(m)}$ satisfying:
\begin{enumerate}
    \item[(i)] $\ell(b)=m$ is minimal among all counterexamples, and
    \item[(ii)]  $p(b)$ is the maximal among all counterexamples $b'$ with $\ell(b')=m$. 
  
\end{enumerate}
Note that if $b=b_{i(1)}+\cdots+b_{i(m)}$ is a counterexample, then since
$b^2,b^3\in A$ and $A$ is graded, the lowest-degree homogeneous parts of
$b^2,b^3$ must lie in $A$; these are exactly $b_{i(1)}^2$ and $b_{i(1)}^3$.
The component $b_{i(p(b))}$, the first homogeneous component of $b$ not
lying in $A$ is called the \emph{critical component} of $b$. Note that in general, counterexample may not exists, but observe that
if counterexamples exist, then minimal counterexamples also exist because minimal length element $b$ exists and also $p(b)$ exists as $b\notin A$. 
\end{defn}

We now show that an extension of graded integral domains is subintegrally closed if and only if it satisfies the homogeneous analogue of condition~(4) in Theorem~\ref{Thm_SIC_Equi}.
\begin{thm}\label{Thm_SIC_Criterio}
    Let $A=A_0\oplus A_1\oplus\cdots$ and $B=B_0\oplus B_1\oplus\cdots$ be two positively graded integral domains with $A\subset B$ and $A_i\subset B_i$, $\forall i\geq 0$. Then the following statements are equivalent.
    \begin{enumerate}
        \item 
        $A$ is subintegrally closed in $B$.
        \item 
        For each homogeneous $x\in B$, if $x^2,x^3\in A$, then $x\in A$.
    \end{enumerate}
\end{thm}
\begin{proof}
$(1)\Rightarrow (2)$ Since $A$ is subintegrally closed in $B$, by Theorem~\ref{Thm_SIC_Equi}
for each $x\in B$, if $x^2,x^3\in A$, then $x\in A$.
In particular for each homogeneous $x\in B$, if $x^2,x^3\in A$, then $x\in A$.
\par
$(2)\Rightarrow (1)$
Suppose, for contradiction, that $A$ is not subintegrally closed in $B$. Then a counterexample exists (Definition~\ref{Def_Counter_Exm}), so by the
last statement of that definition a minimal counterexample
\[
b = b_{i(1)}+b_{i(2)}+\cdots+b_{i(m)}, \qquad 0\ne b_{i(j)}\in B_{i(j)},
\quad i(1)<i(2)<\cdots<i(m),
\]
exists, with $\ell(b)=m$, minimal length among all counterexamples and $p(b)$ maximal
among counterexamples of length $m$ with the property $b_{i(p(b))}\notin A$. Write $k:=p(b)$.
\par
\medskip
 First, we show that $b_{i(1)}\in A$.
Since $i(1)$ is strictly smaller than every other index appearing in $b$,
the lowest-degree homogeneous component of $b^2$ is $b_{i(1)}^2$, and the
lowest-degree homogeneous component of $b^3$ is $b_{i(1)}^3$. As $A$ is
graded and $b^2,b^3\in A$, we get $b_{i(1)}^2,b_{i(1)}^3\in A$. Since
$b_{i(1)}$ is homogeneous, the hypothesis gives $b_{i(1)}\in A$. In
particular $k=p(b)\ge 2$.
\par
\smallskip
  {\bf Claim 1:} $2b_{i(1)}b\in A$.

  Proof of claim 1:
First we observe that
\begin{equation}\label{eq1}
(2b_{i(1)}b)^2 = 4b_{i(1)}^2b^2\in A \,\, \text{and}\,\,
(2b_{i(1)}b)^3 = 8b_{i(1)}^3b^3\in A. 
\end{equation}

Now consider the homogeneous component of $b^2$ in degree $i(1)+i(k)$. Any pair
of indices $(u,v)$ among $i(1),\dots,i(m)$, with repetition contributing to
this degree, other than $(i(1),i(k))$ and $(i(k),i(1))$, must involve only
indices strictly less than $i(k)$; by definition of $k=p(b)$, all such
components $b_{i(1)},\dots,b_{i(k-1)}$ lie in $A$, so all such contributions
lie in $A$. Hence $(i(1)+i(k))$-th degree components of $b^2$ is
\[
2\,b_{i(1)}b_{i(k)} + (\text{terms in } A).
\]
Since $b^2\in A$ and $A$ is graded, this forces $2b_{i(1)}b_{i(k)}\in A$.

If $\ell(2b_{i(1)}b)=0$, then $2b_{i(1)}b$ already lies in $A$. So we can assume $\ell(2b_{i(1)}b)\neq0$.
We compare $\ell(2b_{i(1)}b)$ with $\ell(b)=m$ by considering the following two cases.
\par\noindent \textbf{Case-I:} If $2b_{i(1)}b_{i(j)}=0$ for some $j$, then $\ell(2b_{i(1)}b) < m$. Since $(2b_{i(1)}b)^2, (2b_{i(1)}b)^3 \in A$ by (\ref{eq1}) and $m$ is minimal among all counterexamples, $2b_{i(1)}b$ cannot itself be a counterexample of smaller length; hence $2b_{i(1)}b\in A$.
\par\noindent \textbf{Case-II:} If $2b_{i(1)}b_{i(j)}\ne 0$ for all $j$, then $\ell(2b_{i(1)}b)=m$. We already observed, $b_{i(1)}\in A$, so components with indices $i(1),\dots,i(k-1)$ of $2b_{i(1)}b$ lie in $A$; combined with $2b_{i(1)}b_{i(k)}\in A$ just shown in the above, this gives $p(2b_{i(1)}b) \ge k+1 > p(b)$. Since $p(b)$ is maximal among counterexamples of length $m$, $2b_{i(1)}b$ cannot be such a counterexample; hence $2b_{i(1)}b\in A$. In either case, $2b_{i(1)}b\in A$. This completes the proof of claim 1.
\par
\medskip
 {\bf Claim 2:} $3b_{i(1)}^2b\in A$.
 
 Proof of the claim 2:
As noted above, observe that 
\begin{equation}\label{eq2}
(3b_{i(1)}^2b)^2 = 9b_{i(1)}^4b^2\in A \,\, \text{and}\,\,
(3b_{i(1)}^2b)^3 = 27b_{i(1)}^6b^3\in A. 
\end{equation}
Consider the homogeneous component of $b^3$ in degree $2i(1)+i(k)$. The term $b_{i(1)}^2b_{i(k)}$
occurs with multiplicial coefficient $3$ (from the three orderings of the
multiset $\{i(1),i(1),i(k)\}$), and every other contributing triple of
indices involves only indices strictly less than $i(k)$, hence lies in $A$
by definition of $k=p(b)$. Thus $(2i(1)+i(k))$-th degree components of $b^3$ is 
\[
 3\,b_{i(1)}^2b_{i(k)} + (\text{terms in }A),
\]
forcing $3b_{i(1)}^2b_{i(k)}\in A$.

If $\ell(3b_{i(1)}^2b)=0$, then $3b_{i(1)}^2b$ already lies in $A$. So we can assume $\ell(3b_{i(1)}^2b)\neq0$.
The same dichotomy as previous step, we consider two cases. 
\par\noindent \textbf{Case-I:} If $3b_{i(1)}^2b_{i(j)}=0$ for some $j$, then $\ell(3b_{i(1)}^2b) < m$. Since $(3b_{i(1)}^2b)^2$, $(3b_{i(1)}^2b)^3\in A$ by (\ref{eq2}) and $m$ is minimal among all counterexamples, $3b_{i(1)}^2b$ cannot itself be a counterexample of smaller length; hence $3b_{i(1)}^2b\in A$.
\par\noindent \textbf{Case-II:}
If $3b_{i(1)}^2b_{i(j)}\ne 0$ for all $j$, then $\ell(3b_{i(1)}^2b)=m$. We already observed, $b_{i(1)}\in A$, so components with indices $i(1),\dots,i(k-1)$ of $3b_{i(1)}^2b$ lie in $A$; combined with $3b_{i(1)}^2b_{i(k)}\in A$ just shown in the above, this gives $p(3b_{i(1)}^2b) \ge k+1 > p(b)$. Since $p(b)$ is maximal among counterexamples of length $m$, $3b_{i(1)}^2b$ cannot be such a counterexample; hence $3b_{i(1)}^2b\in A$. In either case, $3b_{i(1)}^2b\in A$. This completes the proof of our claim 2.
\par
\medskip
Let $b' := b - b_{i(1)}$. Since $b_{i(1)}\in A$, if $b'\in A$ then
$b = b' + b_{i(1)} \in A$, contradicting $b\notin A$. Hence $b'\notin A$.
Expanding,
\[
(b-b_{i(1)})^2 = b^2 - 2b_{i(1)}b + b_{i(1)}^2,
\]
\[
(b-b_{i(1)})^3 = b^3 - 3b_{i(1)}b^2 + 3b_{i(1)}^2b - b_{i(1)}^3.
\]
Every term on the right-hand side lies in $A$: $b^2,b^3\in A$ by hypothesis;
$b_{i(1)}^2,b_{i(1)}^3\in A$ as observed; $2b_{i(1)}b\in A$, $3b_{i(1)}^2b\in A$ just shown in previous steps; and $3b_{i(1)}b^2\in A$ since $b_{i(1)}\in A$
and $b^2\in A$. Hence $(b')^2,(b')^3\in A$, so $b'$ is a counterexample.
But $b'$ has one fewer nonzero homogeneous component than $b$, so
$\ell(b') = m-1 < m = \ell(b)$, contradicting the minimality of $\ell(b)$
among all counterexamples.
This contradiction shows no counterexample exists. Hence $A$ is
subintegrally closed in $B$.
\end{proof}

\begin{defn} \label{Defn_SIC_Graded}
    Let $A = A_0 \oplus A_1 \oplus \cdots$ be a positively graded integral domain and let $S$ be the multiplicatively closed set of non-zero homogeneous elements of $A$. Then the localization $S^{-1}A$ inherits a natural $\mathbb{Z}$-grading, given by
   
    $$(S^{-1}A)_{n}:= \left\{ \frac{a}{b} \ | \  a, b (\neq 0),  \ \text{homogeneous elements in $A$ with}  \ \deg(a)-\deg(b)=n \   \right\},$$
   
    so that $S^{-1}A = \bigoplus_{n \in \mathbb{Z}} (S^{-1}A)_n$ is a graded integral domain (see \cite[page~78]{Bourbaki_Book_72}). The integral closure $\bar{A}$ of $A$ is then a graded subring of $S^{-1}A$, written as $\bar{A} = \bar{A_0} \oplus\bar{A_1} \oplus \cdots$ (see \cite[page 322]{Bourbaki_Book_72}).
\par
 Now, let $A = A_0 \oplus A_1 \oplus \cdots$ and $B = B_0 \oplus B_1 \oplus \cdots$ be two positively graded integral domains such that $A \subset B$ and $A_i \subset B_i$ for all $i \geq 0$, and assume that $B$ is integral over $A$. Similar to the seminormalization of graded rings (see page~2 of \cite{An81}), we will show in Proposition~\ref{Prop_SIC_closure_graded} that the subintegral closure ${_B^+A}$ is also a graded subring of $B$.
\end{defn}
We begin with the following standard lemma, which will be used in the proof of Proposition~\ref{Prop_SIC_closure_graded}.

\begin{lem}\label{lem:SIC_closure_min}
Let $A\subset B$ be an extension of rings and let ${}_B^+A$ denote the subintegral closure of $A$ in $B$. Then
\begin{enumerate}
\item[(a)] ${}_B^+A$ is subintegrally closed in $B$.
\item[(b)] ${}_B^+A$ is the smallest subintegrally closed subring of $B$
containing $A$, i.e., if $D$ is a subring with $A\subset D\subset B$ and $D$
is subintegrally closed in $B$, then ${}_B^+A\subset D$.
\end{enumerate}
\end{lem}
\begin{proof}
(a) By \cite[Section~5]{Swan1980}, ${}_B^+A$ is the union of a filtered
system $\{T_\lambda\}_{\lambda\in\Lambda}$ of subrings of $B$, where each
$T_\lambda$ is the top term of some finite chain of elementary
subintegral extensions
\[
A=T_0\subset T_1\subset\cdots\subset T_\lambda, \qquad T_{i+1}=T_i[t_i]
\text{ for some } t_i\in B \text{ with } t_i^2,t_i^3\in T_i;
\]
Let $x\in B$ with $x^2,x^3\in {}_B^+A$. Then $x^2\in T_\lambda$ and
$x^3\in T_\mu$ for some $\lambda,\mu\in\Lambda$, and by filtered-ness there
is $\gamma\in\Lambda$ with $x^2,x^3\in T_\gamma$. Then $T_\gamma\subset
T_\gamma[x]$ is itself an elementary subintegral extension, so appending
it to the chain for $T_\gamma$ shows that $A\subset T_\gamma[x]$ is
subintegral. Since ${}_B^+A$ is the largest subintegral extension of $A$
in $B$, this gives $T_\gamma[x]\subset {}_B^+A$; in particular
$x\in{}_B^+A$. Hence ${}_B^+A$ is subintegrally closed in $B$.
\par
\smallskip
(b) It suffices to show $T_\lambda\subset D$ for every $\lambda\in\Lambda$
as in (a), since then ${}_B^+A=\bigcup_\lambda T_\lambda\subset D$. Fix
such a chain $A=T_0\subset T_1\subset\cdots\subset T_n=T_\lambda$ and
prove $T_i\subset D$ by induction on $i$.
For $i=0$, $T_0=A\subset D$ by hypothesis. Assume $T_i\subset D$. Since
$T_{i+1}=T_i[t_i]$ with $t_i^2,t_i^3\in T_i\subset D$, the extension
$D\subset D[t_i]$ is elementary subintegral, hence subintegral. As
$t_i\in B$, we have $D\subset D[t_i]\subset B$; since $D$ is
subintegrally closed in $B$, this forces $D[t_i]=D$, i.e.\ $t_i\in D$.
Thus $T_{i+1}=T_i[t_i]\subset D$.
By induction, $T_\lambda\subset D$ for every $\lambda\in\Lambda$, and
therefore ${}_B^+A\subset D$.
\end{proof}

\begin{prop}\label{Prop_SIC_closure_graded}
Let $A=A_0\oplus A_1\oplus\cdots$ and $B=B_0\oplus B_1\oplus\cdots$ be two
positively graded integral domains with $A\subset B$ and $A_i\subset B_i$ for
all $i\ge 0$. Then the subintegral closure $C:={}_B^+A$ of $A$ in $B$ is a
graded subring of $B$; more precisely we have the following
\[
C=\bigoplus_{i\geq 0}C_i,
\qquad
C_i=C\cap B_i, \qquad C_0={}_{B_0}^+A_0.
\]
\end{prop}

\begin{proof}
Let
\[
\Gamma \;:=\; \bigoplus_{i\ge 0}\bigl(C\cap B_i\bigr)\ \subset\ B.
\]
We want to prove that
\emph{$\Gamma$ is a graded subring of $B$ with $A\subset\Gamma\subset C$.}
Let $\gamma,\delta\in\Gamma$, written as finite sums $\gamma=\sum_i\gamma_i$
and $\delta=\sum_j\delta_j$ with $\gamma_i,\delta_j\in C\cap B_i$,
$C\cap B_j$ respectively. Then $\gamma+\delta\in\Gamma$ trivially. Since
$C$ is a ring, each product $\gamma_i\delta_j$ lies in $C\cap B_{i+j}$;
grouping the terms of $\gamma\delta$ by total degree $d$ shows that its
degree-$d$ part, $\sum_{i+j=d}\gamma_i\delta_j$, again lies in $C\cap
B_d$, so $\gamma\delta\in\Gamma$. Also $1\in A\cap B_0\subset\Gamma$.
Hence $\Gamma$ is a subring of $B$, where the graded pieces $\Gamma_i=C\cap B_i$. Since $A$ is graded and $A\subset C$, each
$A_i\subset C\cap B_i=\Gamma_i$, so $A\subset\Gamma$; and since each
$\Gamma_i\subset C$, also $\Gamma\subset C$.

\par
\smallskip
Now we prove that $\Gamma$ is subintegrally closed in $B$. The extension
$\Gamma\subset B$ consists of two positively graded integral domains
with $\Gamma_i\subset B_i$ for all $i\ge0$, so
Theorem~\ref{Thm_SIC_Criterio} applies: it suffices to check that
whenever a homogeneous $x\in B$ satisfies $x^2,x^3\in\Gamma$, then
$x\in\Gamma$. So let $x\in B_j$ be homogeneous with
$x^2,x^3\in\Gamma\subset C$. By Lemma~\ref{lem:SIC_closure_min}(a), $C$
is subintegrally closed in $B$, so by the equivalence
$(1)\Leftrightarrow(4)$ of Theorem~\ref{Thm_SIC_Equi}, $x^2,x^3\in C$
forces $x\in C$. As $x\in B_j$, this gives $x\in C\cap
B_j=\Gamma_j\subset\Gamma$, so we
conclude that $\Gamma$ is subintegrally closed in $B$.
 Since $A\subset\Gamma\subset B$ and $\Gamma$ is
subintegrally closed in $B$, Lemma~\ref{lem:SIC_closure_min}(b) gives
$C\subset\Gamma$. Combined with $\Gamma\subset C$ from above, we obtain
$C=\Gamma$, i.e.
\[
C=\bigoplus_{i\geq 0}C_i
\]
which is exactly the assertion that ${}_B^+A$ is a graded subring of $B$.
\par
\smallskip
For the last assertion, we apply the
degree-zero projection to a finite elementary subintegral chain starting
at $A$ gives such a chain starting at $A_0$: the square-and-cube
relations are preserved by the projection. Thus every element of
$C\cap B_0$ lies in ${}_{B_0}^+A_0$. Conversely, a finite elementary
chain inside $B_0$ can be extended along $A_0\subset A$ by adjoining
the same generators to $A$, giving the reverse inclusion. Hence $C_0={}_{B_0}^+A_0$.
\end{proof}

We now apply Theorem~\ref{Thm_SIC_Criterio} to establish a graded analogue of the result \cite[Theorem~3]{An81} as follows.
\begin{thm}\label{Thm_Iso_SIC}
    Let $A=A_0\oplus A_1\oplus\cdots$ and $B=B_0\oplus B_1\oplus\cdots$ be two positively graded integral domains with $A\subset B$ and $A_i\subset B_i$, $\forall i\geq 0$. Then the following statements are equivalent.
    \begin{enumerate}
        \item 
        $A$ is subintegrally closed in $B$.
        \item 
         $A_0$ is subintegrally closed in $B_0$ and the natural map $\CI(A_{0}, B_{0})\rightarrow \CI(A,B)$ is an isomorphism.
    \end{enumerate}
\end{thm} 
\begin{proof}
    $(1)\Rightarrow (2)$  Let $x \in B_0$ be such that $x^2, x^3 \in A_0$. Then clearly $x \in B$, and $x^2, x^3 \in A$. Since $A$ is subintegrally closed in $B$ by assumption, it follows that $x \in A$. But as $\deg(x) = 0$ in $B$ and $x\in A$, we conclude that $x \in A_0$. Therefore, by Theorem~\ref{Thm_SIC_Equi}, $A_0$ is subintegrally closed in $B_0$.
  Since $A$ is subintegrally closed in $B$, it follows from \cite[Theorem~1.5]{Sadhu and Singh} that the canonical map $\mathcal{I}(A,B) \to \mathcal{I}(A[X], B[X])$ is an isomorphism. Therefore, applying  Lemma~\ref{lem:Sa_3.1}, we conclude that $\CI(A_{0}, B_{0})\rightarrow \CI(A,B)$ is an isomorphism.
\par
\smallskip
$(2)\Rightarrow (1)$
Let $\iota:(A_0,B_0)\hookrightarrow(A,B)$ be the inclusion of ring extensions and assume that the map $\CI(\iota): \CI(A_{0}, B_{0})\rightarrow \CI(A,B)$ is an isomorphism and $A_0$ is subintegrally closed in $B_0$. We aim to show that $A$ is subintegrally closed in $B$. By Theorem~\ref{Thm_SIC_Criterio}, it suffices to prove that for a homogeneous element $b \in B$, if $b^2, b^3 \in A$, then $b \in A$. 
If $\deg(b)=0$, then $\deg(b^2)=\deg(b^3)=0$. Hence $b\in B_0$ and $b^2,b^3\in A_0$. Since $A_0$ is subintegrally closed in $B_0$, it follows that $b\in A_0$.
\par
Thus, we may assume that $\deg(b) > 0$.
Let
$\varepsilon:(A,B)\longrightarrow(A_0,B_0)$,
be the degree-zero projection.
Clearly $\varepsilon\circ\iota=\mathrm{id}_{(A_0,B_0)}.$
Since $\CI$ is a functor from category of ring extensions to abelian groups, this gives
\[
  \CI(\varepsilon)\circ\CI(\iota)=\CI(\varepsilon\circ\iota)
  =\mathrm{id}_{\CI(A_0,B_0)}.
\]
By assumption $\CI(\iota)$ is an isomorphism, so we may compose both sides
on the right with $\CI(\iota)^{-1}$ and obtain
\[
  \CI(\varepsilon)
  =\CI(\varepsilon)\circ\CI(\iota)\circ\CI(\iota)^{-1}
  =\CI(\iota)^{-1}.
\]
Thus $\CI(\varepsilon)$ is the inverse of an isomorphism, and hence is itself
an isomorphism. In particular, $\CI(\varepsilon)$ is injective.
\par
Let $I := \langle b^2, 1 + b \rangle$ and $J := \langle b^2, 1 - b \rangle$ be two $A$-submodules of $B$. Then
\[
IJ = \langle b^4,\, b^2 + b^3,\, b^2 - b^3,\, 1 - b^2 \rangle \subset A.
\]
Note that
\[
(1 + b)(1 - b)(1 + b^2) = (1 - b^2)(1 + b^2) = 1 - b^4 \in IJ.
\]
Therefore,
\[
1 = b^2 \cdot b^2 + (1 - b^4) \in IJ,
\]
and hence $IJ = A$. It follows that both $I$ and $J$ are invertible $A$-submodules of $B$. 
Moreover,
\[
\CI(\varepsilon)(I)=(0,1){A_0}=A_0.
\]
Injectivity of $\CI(\varepsilon)$ gives $I=A$, hence $1+b\in A$ and
$b\in A$, which proves that $A$ is subintegrally closed in $B$.
\end{proof}

As an interesting consequence of our results, we obtain the following corollary in the case where $A_0 = B_0 = k$ is a field.
\begin{cor}\label{Cor_Equi_Trivality}
    Let $A=A_0\oplus A_1\oplus\cdots$ and $B=B_0\oplus B_1\oplus\cdots$ be two positively graded integral domains with $A\subset B$, $A_i\subset B_i$, $\forall i\geq 0$, and $A_0=B_0=k$ a field. Then the following conditions are equivalent.
    \begin{enumerate}
        \item 
        $A$ is subintegrally closed in $B$.
        \item 
        $\CI(A,B)=(1)$.
        \item 
        $\CI(A[X], B[X])=(1)$.
    \end{enumerate}
\end{cor}
\begin{proof}
  $(1)\Rightarrow (2)$ Since $A$ is subintegrally closed in $B$ and $\mathcal{I}(A_0, B_0) = (1)$ it follows from Theorem~\ref{Thm_Iso_SIC} that $\mathcal{I}(A, B) \cong \mathcal{I}(A_0, B_0) = (1)$.
    \par
    $(2)\Rightarrow (1)$
     Since the composition $(A_0, B_0) \to (A, B) \to (A_0, B_0)$ given by inclusion followed by retraction is the identity in the category of ring extensions. Applying the functor $\CI$ yields a composition 
\[
\CI(A_0, B_0) \to \CI(A, B) \to \CI(A_0, B_0)
\]
that is also the identity. It follows that the first map $\CI(A_0, B_0) \to \CI(A, B)$ is injective. By assumption $\CI(A, B) = (1)$, we must have $\CI(A_0, B_0) = (1)$.
Thus, the map $\CI(A_0, B_0) \to \CI(A, B)$
is trivially an isomorphism.
Since $A_0$ is trivially subintegrally closed in $B_0$, it follows from Theorem~\ref{Thm_Iso_SIC} that $A$ is subintegrally closed in $B$.
    \par
 $(1)\Rightarrow (3)$ 
 If $A$ is subintegrally closed in $B$, then by \cite[Theorem~1.5]{Sadhu and Singh}, the natural map $\CI(A, B) \rightarrow \CI(A[X], B[X])$ is an isomorphism. By Theorem~\ref{Thm_Iso_SIC}, the subintegral closedness of $A$ in $B$ implies that the natural map $\CI(A_0, B_0) \rightarrow \CI(A, B)$ is an isomorphism. Since $\CI(A_0, B_0)=(1)$, combining these two isomorphisms, we conclude that $\CI(A[X], B[X]) = (1)$.
\par
$(3)\Rightarrow (1)$
Since the composition $(A, B) \to (A[X], B[X]) \to (A, B)$ given by inclusion followed by retraction is the identity in the category of ring extensions. Applying the functor $\CI$ yields a composition 
\[
\CI(A, B) \to \CI(A[X], B[X]) \to \CI(A, B)
\]
that is also the identity. It follows that the natural map $\CI(A, B) \to \CI(A[X], B[X])$ is injective. By assumption $\CI(A[X], B[X]) = (1)$, we must have $\CI(A, B) = (1)$.
Furthermore, since $\CI(A_0, B_0) = (1)$, the natural map
$\CI(A_0, B_0) \to \CI(A, B)$
is trivially an isomorphism. As $A_0$ is trivially subintegrally closed in $B_0$, it then follows from Theorem~\ref{Thm_Iso_SIC} that $A$ is subintegrally closed in $B$.
\end{proof}

\begin{exm}\label{Ex_Z_grading} Here we provide an example which establishes the fact that 
the $\mathbb{N}$-grading hypothesis cannot be replaced by a $\mathbb{Z}$-grading.
Let $k$ be a field and consider
\[
  A=k[x]\;\subset\; B=k[x,x^{-1}],
\]
with the standard compatible $\mathbb{Z}$-gradings where $\deg x=1$. Then
$A_0=B_0=k$.
\par
Let $b\in B$ with $b^2,b^3\in A$. Then $b$ is a root of the monic polynomial
$T^2-b^2\in A[T]$, so $b$ is integral over $A$. Since $A=k[x]$ is a UFD, it is
integrally closed in $k(x)\supset B$, and therefore $b\in A$.
\par
By the exact sequence of Theorem~\ref{Roberts_Sq},
\[
  1 \to \U(A) \to \U(B) \xrightarrow{\ \theta\ } \CI(A,B)
  \xrightarrow{\ \mathrm{cl}\ } \Pic(A) \to \Pic(B).
\]
Since $A=k[x]$ is a PID, $\Pic(A)=(1)$. Hence $\mathrm{cl}$ is the trivial map,
$\theta$ is surjective, and $\ker\theta=\U(A)$. 
Moreover, $\U(A)=k^{*}$ and $\U(B)=\{cx^{n} : c\in k^{*},\ n\in\Z\}\cong k^{*}\oplus\Z$, where $k^{*}=k\setminus\{0\}$. Consequently,
\[
  \CI(A,B)\;\cong\;\U(B)/\U(A)\;=\;(k^{*}\oplus\Z)/k^{*}\;\cong\;\Z.
\]
Here $A_0=B_0=k$, and the only $k$-submodules of $k$ are $0$ and $k$. Only $k$
is invertible, so $\CI(k,k)=(1)$.

\smallskip
Consequently, for the inclusion $\iota:(A_0,B_0)\hookrightarrow(A,B)$ the map
\[
  \CI(\iota):\ (1)=\CI(A_0,B_0)\longrightarrow \CI(A,B)\cong\Z
\]
is not an isomorphism, even though $A$ is subintegrally closed in $B$ and
$A_0=B_0$. Thus, once negative degrees are allowed, the isomorphism
$\CI(A_0,B_0)\cong\CI(A,B)$ fails.
\end{exm}

\begin{exm}
In this example, we see that ungraded
subintegrally closed ring extension $A\subset B$ with nontrivial $\mathcal{I}(A,B)$.
\par
Consider
\[
A := \frac{\R[x,y]}{\langle x^2+y^2-1\rangle}, \qquad
B := \frac{\C[x,y]}{\langle x^2+y^2-1\rangle} \;=\; A\otimes_{\R}\C.
\]
Both $A$ and $B$ are integral domains, but both are ungraded.
Since $\C=\R\oplus\R i$, tensoring with $A$ gives $B=A\otimes_\R\C = A\otimes_\R\R \oplus A\otimes_\R \R i \cong A\oplus Ai\cong A[i]$; equivalently, $B\cong A[T]/(T^2+1)$ via $T\mapsto i$. Thus every $b\in B$ has a unique expression $b=p+qi$ with $p,q\in A$.
\par
We verify the criterion of Theorem~\ref{Thm_SIC_Equi}(4) directly. Let $x=p+qi\in B$ with $p,q\in A$ satisfy $x^2,x^3\in A$. Then $x^2 = (p^2-q^2) + 2pq\,i$.
Since $x^2\in A$, its coefficient of $i$ must vanish, i.e. $2pq=0$ in $A$, and as $\R\subset A$ we may divide by $2$, giving $pq=0$. As $A$ is a domain because $x^2+y^2-1$ is irreducible over $\R$, we get $p=0$ or $q=0$. If $q=0$, then $x=p\in A$, as required. If $p=0$, then $x=qi$, and $x^3 = x^2\cdot x = (-q^2)(qi) = -q^3 i$. Since $x^3\in A$, its coefficient of $i$ must vanish, i.e. $q^3=0$, forcing $q=0$.
Hence $x=p\in A$. By Theorem~\ref{Thm_SIC_Equi}(4), it follows that  $A$ is subintegrally closed in $B$.
\par
Now we claim that $\Pic(B)=(1)$. Setting $u:=x+iy,\ v:=x-iy\in B$, the relation
    $x^2+y^2=1$ becomes $uv=1$, and one checks directly that
    $x\mapsto \tfrac{u+u^{-1}}{2}$, $y\mapsto\tfrac{u-u^{-1}}{2i}$ defines an isomorphism $B\cong \C[u,u^{-1}]$. As a localization of the PID $\C[u]$, $\C[u,u^{-1}]$ is itself a PID, hence a UFD, so by\cite[Example~2.22 (F)]{La99} we get $\Pic(B)=(1)$.
 The classical computation of the Picard group of the real circle algebra is given by $\Pic(A)\cong\Z/2\Z$ (see \cite[Sect.~5.1 (1)]{Mo02})).
Feeding $\Pic(A)\cong\Z/2\Z$ and $\Pic(B)=(1)$ into the exact sequence of Theorem~\ref{Roberts_Sq},
\[
1 \to \U(A) \to \U(B) \xrightarrow{\ \theta\ } \CI(A,B)
\xrightarrow{\ \mathrm{cl}\ } \Pic(A) \to \Pic(B)=(1),
\]
shows $\mathrm{cl}$ is surjective onto $\Z/2\Z$, giving
$\CI(A,B)/\IIm(\theta)\cong\Z/2\Z$ and hence again $\CI(A,B)\neq(1)$.
\end{exm}

\par
\medskip
The following example shows that for an extension of positively graded integral domains 
\[
A = A_0 \oplus A_1 \oplus \cdots \quad  \subset \quad B = B_0 \oplus B_1 \oplus \cdots,
\]
with $A_i \subset B_i$, for all $i \geq 0$, the map
$\CI(A_0, B_0) \to \CI(A, B)$
is an isomorphism, even when neither $A$ is subintegrally closed in $B$ nor $A_0$ is subintegrally closed in $B_0$.

\begin{exm}\label{Exm_Iso_Not_SIC}
Let $k$ be any field. We define $A := k[x^2, x^3, xy, y]$ and
$B := k[x, y]$. Assigning degrees $\deg(x) = 0$ and $\deg(y) = 1$
makes $A$ and $B$ graded integral domains, with degree-zero components
$A_0 = k[x^2, x^3]$ and $B_0 = k[x]$. Since $x^2, x^3 \in A$ but
$x \notin A$, the extension $A \subset B$ is not subintegrally closed;
the same relations show $A_0 \subset B_0$ is not subintegrally closed
either.
By \cite[Example~5]{An81}, the natural map
$\Pic(A_0) \to \Pic(A)$ is an isomorphism. Viewing the inclusion
\[
(k[x^2, x^3] \subset k[x]) \hookrightarrow (k[x^2, x^3, xy, y] \subset k[x, y])
\]
as a morphism in the category of ring extensions, Theorem~\ref{Roberts_Sq}
yields the following commutative diagram with exact rows:
\begin{center}
{\fontsize{7.5}{8}\selectfont
\begin{tikzcd}
1 \arrow[r] & \U(k[x^2, x^3]) \arrow[r] \arrow[d, "="] & \U(k[x]) \arrow[d, "="] \arrow[r] & \CI(k[x^2, x^3], k[x]) \arrow[d] \arrow[r] & \Pic(k[x^2, x^3]) \arrow[d, "\cong "] \arrow[r] & \Pic(k[x]) \arrow[d, "="] \\
1 \arrow[r] & \U(k[x^2, x^3, xy, y]) \arrow[r]           & \U(k[x,y]) \arrow[r]           & \CI(k[x^2, x^3, xy, y], k[x,y]) \arrow[r]           & \Pic(k[x^2, x^3, xy, y]) \arrow[r]           & \Pic(k[x,y]).
\end{tikzcd}
}
\end{center}
\medskip
We identify the outer four vertical maps. First,
$\U(k[x^2, x^3]) = \U(k[x^2, x^3, xy, y]) = k^*$ and
$\U(k[x]) = \U(k[x, y]) = k^*$, where $k^* := k \setminus \{0\}$,
so the two leftmost vertical maps are the identity. Next, $k[x]$
and thus $k[x, y]$ are both unique factorization domains, hence by\cite[Example~2.22 (F)]{La99} have
trivial Picard group, so $\Pic(k[x]) = \Pic(k[x, y]) = (1)$ and the
rightmost vertical map is likewise the identity. Finally, the map
$\Pic(k[x^2, x^3]) \to \Pic(k[x^2, x^3, xy, y])$ is an isomorphism
by \cite[Example~5]{An81}, as noted above.
\par
With four of the five vertical maps now identified as isomorphisms,
the five lemma (see \cite[Theorem~1.9.9]{Wang_Kim_Book}) forces the
remaining map,
\[
\CI(k[x^2, x^3], k[x]) \longrightarrow \CI(k[x^2, x^3, xy, y], k[x, y]),
\]
to be an isomorphism as well. That is, the map
 $\CI(A_0, B_0) \to \CI(A, B)$
is an isomorphism — even though, as observed above, neither
$A_0 \subset B_0$ nor $A \subset B$ is subintegrally closed.

This example motivates the next section, where we correct the defect.
\end{exm}

\section{Almost subintegrally closed ring extensions}
Let $A = A_0 \oplus A_1 \oplus \cdots$ and $B = B_0 \oplus B_1 \oplus \cdots$ be two positively graded integral domains such that $A \subset B$ and $A_i \subset B_i$, for all $i \geq 0$. If $A$ is subintegrally closed in $B$, then $A_0$ is subintegrally closed in $B_0$ (for proof see first paragraph of Theorem~\ref{Thm_Iso_SIC}). However, the converse does not hold in general: subintegral closedness of $A_0$ in $B_0$ does not guarantee that $A$ is subintegrally closed in $B$. For instance, consider $A := k[x^2, x^3,y]$ and $B := k[x, y]$, where $\deg(x) = \deg(y) = 1$ and $k$ is a field. In this case, $A_0 = B_0 = k$, so $A_0$ is clearly subintegrally closed in $B_0$, yet $A$ is not subintegrally closed in $B$. This observation motivates the following definition.
\begin{defn}\label{Defn_ASIC_Graded}
    Let $A=A_0\oplus A_1\oplus\cdots$ and $B=B_0\oplus B_1\oplus\cdots$ be two positively graded integral domains with $A\subset B$ and $A_i\subset B_i$, $\forall i\geq 0$. We say $A$ is \emph{almost subintegrally closed} in $B$ if whenever $x^2,x^3\in A$ for homogeneous $x\in B$ with $\deg(x)>0$, then $x\in A$.
\end{defn}

\begin{prop}\label{prop_SIC_Criterion}
    Let $A=A_0\oplus A_1\oplus\cdots$ and $B=B_0\oplus B_1\oplus\cdots$ be two positively graded integral domains with $A\subset B$ and $A_i\subset B_i$, $\forall i\geq 0$. Then the following conditions are equivalent.
    \begin{enumerate}
        \item 
    $A$ is subintegrally closed in $B$. 
        \item
     $A_0$ is subintegrally closed in $B_0$ and $A$ is almost subintegrally closed in $B$.
    \end{enumerate}
\end{prop}
\begin{proof}
By Theorem~\ref{Thm_SIC_Criterio}, condition (1) is equivalent to the
homogeneous test:
\[
(\ast)\qquad \text{for every homogeneous } x\in B,\ \text{if } x^2,x^3\in A
\text{ then } x\in A.
\]
Since $B$ is \emph{positively} graded, so we may check $(\ast)$ separately in the two exhaustive cases $\deg(x)=0$ and $\deg(x)>0$.
\par
\noindent\textbf{Case-I:} Let $\deg(x)=0$. Here $x\in B_0$, so $x^2,x^3\in B_0$
as well, and since $A_i=A\cap B_i$ for each $i\geq0$, we have
$x^2,x^3\in A \iff x^2,x^3\in A\cap B_0=A_0$; likewise $x\in A \iff
x\in A\cap B_0=A_0$, as $x$ itself lies in $B_0$. Thus the restriction
of $(\ast)$ to degree-zero homogeneous elements reads: for every
$x\in B_0$, $x^2,x^3\in A_0 \Rightarrow x\in A_0$ — precisely the
statement that $A_0$ is subintegrally closed in $B_0$.
\par
\noindent\textbf{Case-II:} Let $\deg(x)>0$. This is exactly
Definition~\ref{Defn_ASIC_Graded}, i.e. the statement that $A$ is almost
subintegrally closed in $B$.
Since every homogeneous element of $B$ falls into exactly one of
these two cases, $(\ast)$ holds if and only if it holds in each case
separately, i.e.\ if and only if $A_0$ is subintegrally closed in
$B_0$ \emph{and} $A$ is almost subintegrally closed in $B$. This is
condition (2), completing the proof.
\end{proof}

\par
\medskip
For a positively graded ring $A=\bigoplus_{i\geq 0}A_i$, write
$\pi_A : A\to A_0$ for the projection onto the degree-zero component,
$\pi_A\bigl(\sum_i a_i\bigr):=a_0$, and $\iota_A:A_0\hookrightarrow A$ for
the inclusion of $A_0$ as the degree-zero summand of $A$. We record the
following elementary fact, used repeatedly below.

\begin{rem}\label{rmk:pi0_ring_hom}
Because $A$ is \emph{positively} graded, the map $\pi_A$ is a ring homomorphism. Indeed,
for $a=\sum_i a_i,\ b=\sum_j b_j\in A$, the degree-$0$ part of $ab$ is
$\sum_{i+j=0}a_ib_j$; since $i,j\geq 0$, the only contributing term is
$i=j=0$, so $\pi_A(ab)=a_0b_0=\pi_A(a)\pi_A(b)$. Also $\pi_A(1)=1$ since
$1\in A_0$. Clearly $\pi_A\circ\iota_A=\mathrm{id}_{A_0}$.
\end{rem}

\begin{thm}\label{Thm_Iso_ASIC}
Let $A=A_0\oplus A_1\oplus\cdots$ and $B=B_0\oplus B_1\oplus\cdots$ be two
positively graded integral domains with $A\subset B$ and $A_i\subset B_i$,
$\forall i\geq 0$. Then the following statements are equivalent.
\begin{enumerate}
    \item $A$ is almost subintegrally closed in $B$.
    \item The natural map $\CI(A_{0},B_{0})\to \CI(A,B)$
    is an isomorphism.
\end{enumerate}
\end{thm}

\begin{proof}
$(1)\Rightarrow(2)$. Assume $A$ is almost subintegrally closed in $B$. Define
\[
A_0' := \{x\in B_0 \mid xA_i\subset A_i \text{ for all } i\geq 1\}.
\]
\smallskip
First, we show that $A_0'$ is a subring of $B_0$ containing $A_0$. Since $A$ is a graded ring and $A_0A_i\subset A_{0+i}=A_i$ for every $i\geq 1$, we have $A_0\subset A_0'$.  Clearly $A_0'\subset B_0$.
Let $x,y\in A_0'$, we want to show $xy\in A_0'$.
For all $a\in A_i$ ($i\geq 1$), $y a\in A_i$ because $y\in A_0'$, and then
$(xy)a=x(ya)\in A_i$ because $y a\in A_i$ and $x\in A_0'$ ; hence $xy\in A_0'$. 
As $A_0'$ is also visibly closed under subtraction, it is a subring of $B_0$.
\par
In this paragraph, we prove that $A_0'$ is subintegrally closed in $B_0$.
Let $x\in B_0$ with $x^2,x^3\in A_0'$. For $a\in A_i$, $i\geq 1$, we have
$(xa)^2=x^2a^2\in A_{2i}$ and $(xa)^3=x^3a^3\in A_{3i}$, since $x^2,x^3\in A_0'$ with $\deg(x^2)=\deg(x^3)=\deg(x)=0$. As $A$ is almost subintegrally closed in $B$ and $xa\in B_i$ is homogeneous of positive degree $i$, this forces $xa\in A_i$. Since this holds for every $i\geq 1$, we get $x\in A_0'$ by definition. Thus $A_0'$ is subintegrally closed in $B_0$.
\par
\smallskip
Let $A':=A_0'\oplus A_1\oplus\cdots$, $B_0':=B_0$, and $B':=B$. Further we have $A_i'=A_i$ for $i\geq1$, $A'\subset B'$, and $A_i'\subset B_i'$ for all $i$.
We prove that $A'$ is a graded subring of $B'$.
To prove this we must check its graded conditions. We consider the following cases.
\begin{itemize}
    \item If $i,j\geq 1$, then $A_i'A_j'=A_iA_j\subset A_{i+j}=A_{i+j}'$, since $A$
    is a graded ring.
    \item If $i=0,\ j\geq 1$ (or symmetrically), then $ A_0'A_j'=A_0'A_j\subset A_j$
    by the definition of $A_0'$.
    \item If $i=j=0$, then $A_0'A_0'\subset A_0'$ as is shown above that $A'_{0}$ is a subring of $B_0$.
\end{itemize}
\par
\smallskip
We now show that $A'$ is subintegrally closed in $B'$. Because of Proposition~\ref{prop_SIC_Criterion}, it suffices to prove two things: $(i)$ $A'_0$ is subintegrally closed in $B'_0$, and $(ii)$ $A'$ is almost subintegrally closed in $B'$. The first was already observed above. Second follows from the fact that $A$ is almost subintegrally closed in $B$ and $A_i=A'_i$, $B_i=B'_i$ for all $i\geq 1$.


\par
\medskip
Consider the diagram
\begin{equation}\label{MilnorSQ_G}
\begin{tikzcd}
A\subset B \arrow[d, "p_2"] \arrow[r, "p_1"] & A'\subset B' \arrow[d, "q_1"] \\
A_0\subset B_0 \arrow[r, "q_2"]
& A_0'\subset B_0'
\end{tikzcd}
\end{equation}
where $p_1$ is induced by the inclusions $A\subset A'$ and $B=B'$; $p_2$ and
$q_1$ are induced by the degree-zero projections $\pi_A=\pi_B|_A$ and
$\pi_{A'}=\pi_{B'}|_{A'}$ of Remark~\ref{rmk:pi0_ring_hom}; and $q_2$ is
induced by the inclusion $A_0\subset A_0'$ and $B_0=B_0'$. One checks directly that $q_1p_1=q_2p_2$, so
\eqref{MilnorSQ_G} commutes.
\par
We want to prove that the above diagram in \eqref{MilnorSQ_G} is a Milnor square in the category of ring extensions. By Definition~\ref{Mil_Sqr_Ring_Ext}, we must check that the underlying two squares 
\begin{equation}\label{MilnorSQ_G-2}
\begin{tikzcd}[column sep=large, row sep=large]
A \arrow[d, "p_{2|A}"'] \arrow[r, "p_{1|A}"] & A' \arrow[d, "q_{1|A'}"]
&&
B \arrow[d, "p_2"'] \arrow[r, "p_1"] & B' \arrow[d, "q_1"] \\
A_0 \arrow[r, "q_{2|A_0}"'] & A_0'
&&
B_0 \arrow[r, "q_2"'] & B_0'
\end{tikzcd}
\end{equation}
are Milnor square in the category of rings.
\begin{itemize}
    \item \emph{$B$-square.} Here $q_2:B_0\to B_0'$ is the identity (as
    $B_0=B_0'$), hence an isomorphism; pulling back along an isomorphism
    reproduces the other object, so $B'\times_{B_0'}B_0\cong B'$ canonically
    via $p_1$, and since $p_1$ is itself an isomorphism ($B'=B$), we get
    $B\cong B'\times_{B_0'}B_0$.
    \item \emph{$A$-square.} We claim the map
    $a\mapsto(p_1(a),p_2(a))$ identifies $A$ with the fiber product
    $A'\times_{A_0'}A_0=\{(a',a_0)\in A'\times A_0 : q_1(a')=q_2(a_0)\}$.
    Writing $a'=a_0'+a_1+a_2+\cdots+a_d\in A'$ (with $a_0'\in A_0'$), the
    pullback condition $q_1(a')=q_2(a_0)$ reads $a_0'=a_0$, i.e.\
    $a_0'\in A_0$. Hence
    $A'\times_{A_0'}A_0\cong\{\,a_0'+a_1+a_2+\cdots+a_d\in A' : a_0'\in A_0\,\}
    = A_0\oplus A_1\oplus A_2\oplus\cdots = A,$
    exactly via $(p_1,p_2)$. So the $A$-square is Cartesian.
    \item \emph{Surjectivity.} The map $q_1:A'\to A_0'$ is surjective: for
    $a_0'\in A_0'$, the element $a_0'+0+0+\cdots+0\in A'$ maps to $a_0'$ under $q_1$.
\end{itemize}
Both squares are thus Cartesian with $q_1$ surjective, so \eqref{MilnorSQ_G} is a Milnor square in
the category of ring extensions.
\par
\smallskip
\noindent Define
\[
p_2' := \iota_B : B_0 \hookrightarrow B, \qquad q_1' := \iota_{B'} : B_0'\hookrightarrow B',
\]
the inclusions of the degree-zero component as a graded summand; note $B_0'=B_0$ and $B'=B$, so $q_1'$ and $p_2'$
are literally the same map, just relabeled to match the two legs of the
square. By Remark~\ref{rmk:pi0_ring_hom}, $\pi_B\circ\iota_B=\mathrm{id}_{B_0}$,
i.e.\ $p_2\circ p_2'=\mathrm{id}_{B_0}$ and $q_1\circ q_1'=\mathrm{id}_{B_0'}$.

It remains to check the restrictions land correctly and split the
$A$-level maps too, as required by Definition~\ref{Defn_Ring_Extn}
(\ref{RingExtn:Item8}):
\begin{itemize}
    \item $p_2'(A_0)\subset A$: since $A_0$ is exactly the degree-zero
    summand of $A$, the element $\iota_B(a_0)=a_0+0+0+\cdots+0$ already lies
    in $A$ for $a_0\in A_0$. Then $p_2|_A\circ p_2'|_{A_0}(a_0)=\pi_B(a_0)=a_0$,
    so $p_2|_A\circ p_2'|_{A_0}=\mathrm{id}_{A_0}$.
    \item $q_1'(A_0')\subset A'$: since $A_0'$ is exactly the degree-zero
    summand of $A'$, $\iota_{B'}(a_0')=a_0'+0+0+\cdots+0\in
    A'$ for $a_0'\in A_0'$, and similarly
    $q_1|_{A'}\circ q_1'|_{A_0'}=\mathrm{id}_{A_0'}$.
\end{itemize}
Hence $p_2$ and $q_1$ are split surjective morphisms of ring extensions,
with splittings $p_2'$ and $q_1'$.
\par
 Observe that
$p_2\circ p_2'=\mathrm{id}_{(A_0,B_0)}$. By functoriality of $\CI$, we get $\CI(p_2)\circ\CI(p_2')=\mathrm{id}_{\CI(A_0,B_0)}$,
so $\CI(p_2')$ is injective and $\CI(p_2)$ is surjective. Thus, to show $\CI(p_2'):\CI(A_{0},B_{0})\to \CI(A,B)$ is an isomorphism, it suffices to show
$\CI(p_2)$ is injective.
\par
By Lemma~\ref{7l1_G} applied to the Milnor square \eqref{MilnorSQ_G}, we get
the exact sequence
\begin{equation}\label{3term exact seq_GG}
\begin{tikzcd}
1\arrow{r}& \CI(A,B)\arrow{r}{\varphi}& \CI(A', B')\oplus \CI(A_{0},B_{0})
\arrow{r}{\psi} & \CI(A_{0}', B_{0}') \arrow{r}{} & 1
\end{tikzcd},
\end{equation}
where $\varphi(J)=(\CI(p_1)(J),\CI(p_2)(J))$ and
$\psi(x,y)=\CI(q_1)(x)\cdot(\CI(q_2)(y))^{-1}$.
Since $A'$ is subintegrally closed in $B'$, Theorem~\ref{Thm_Iso_SIC}
applies to the extension $A'\subset B'$ gives directly that
\[
\CI(q_1'):\CI(A_0',B_0')\longrightarrow \CI(A',B')
\]
is an isomorphism. Since $q_1\circ q_1'=\mathrm{id}_{(A_0',B_0')}$,
functoriality gives $\CI(q_1)\circ\CI(q_1')=\mathrm{id}_{\CI(A_0',B_0')}$;
as $\CI(q_1')$ is bijective, this forces
$\CI(q_1)=\bigl(\CI(q_1')\bigr)^{-1}$, so $\CI(q_1)$ is also an
isomorphism, in particular injective.
\par
We now show $\CI(p_2):\CI(A,B)\to\CI(A_0,B_0)$ is injective. Suppose
$J\in\CI(A,B)$ with $\CI(p_2)(J)=1$. Computing:
\begin{align*}
(\psi\circ\varphi)(J)
&=\psi\bigl(\CI(p_1)(J),\CI(p_2)(J)\bigr) \\
&=\psi\bigl(\CI(p_1)(J),1\bigr) \\
&=\CI(q_1)(\CI(p_1)(J))\cdot \bigl(\CI(q_2)(1)\bigr)^{-1} \\
&=\CI(q_1)(\CI(p_1)(J)).
\end{align*}
By exactness of
\eqref{3term exact seq_GG}, $(\psi\circ\varphi)(J)=1$. Hence $\CI(q_1)(\CI(p_1)(J))=1$; since $\CI(q_1)$ is injective,
$\CI(p_1)(J)=1$. Therefore
\[
\varphi(J)=\bigl(\CI(p_1)(J),\CI(p_2)(J)\bigr)=(1,1),
\]
and since $\varphi$ is injective, $J=1$. This shows $\CI(p_2)$ is injective. As noted above, this in turn forces
$\CI(p_2'):\CI(A_{0},B_{0})\to \CI(A,B)$ to be an isomorphism.
\par
\medskip
$(2)\Rightarrow (1)$
   In the proof of Theorem~\ref{Thm_Iso_SIC}, part $(2) \Rightarrow (1)$ demonstrates that if the map $\CI(p_2'):\CI(A_{0},B_{0})\to \CI(A,B)$ is surjective, then for any homogeneous element $b \in B$ with $\deg(b) > 0$, the condition $b^2, b^3 \in A$ implies $b \in A$. In other words, $A$ is almost subintegrally closed in $B$. This completes the proof.
\end{proof}
\par
\medskip 
Observe that the proof of Theorem~\ref{Thm_Iso_ASIC} provide a general structure for extensions of almost subintegrally closed integral domains. Specifically, let 
\[
A = A_0 \oplus A_1 \oplus \cdots \quad \text{and} \quad B = B_0 \oplus B_1 \oplus \cdots
\]
be two positively graded integral domains with $A \subset B$ and $A_i \subset B_i$ for all $i \geq 0$, and suppose that $A$ is subintegrally closed in $B$. Then, for any subrings $A_0'$ of $ A_0$ and $B_0'$ of $B_0$ with $A'_0\subset B'_0$; the graded ring $A' := A_0' \oplus A_1 \oplus \cdots$
is almost subintegrally closed in $B' := B_0' \oplus B_1 \oplus \cdots.$

\begin{exm}
Let $k$ be any field and set $A=B=k[x,y]$, graded by $\deg(x)=0$,
$\deg(y)=1$, so that
\[
A=A_0\oplus A_1\oplus\cdots,\qquad B=B_0\oplus B_1\oplus\cdots,
\qquad A_0=B_0=k[x].
\]
Trivially, $A=k[x,y]$ is subintegrally closed in $B=k[x,y]$. We now show that this subintegral closedness can be lost — while almost
subintegral closedness, and the isomorphism $\CI(A_{0}',B_{0}')\to \CI(A',B')$, both
persist — once we pass to proper subrings of the degree-zero piece.

For any subrings $A_0'\subset A_0$ and $B_0'\subset B_0$, form the
graded rings
\[
A' := A_0'\oplus A_1\oplus A_2\oplus\cdots,\qquad
B' := B_0'\oplus B_1\oplus B_2\oplus\cdots.
\]
By Definition~\ref{Defn_ASIC_Graded}, $A'$ is \emph{automatically}
almost subintegrally closed in $B'$, for \emph{any} choice of
$A_0'\subset B_0'$: since $A'$ and $B'$ agree in every positive
degree, a homogeneous $x\in B'$ of degree $>0$ already lies in
$A_i'=A_i=B_i=B_i'$, so the condition $x^2,x^3\in A'$ has nothing
left to enforce.

Take, specifically, $A_0':=k[x^2,x^3]$ and $B_0':=k[x]$, so that
\[
A' = k[x^2,x^3,xy,y],\qquad B' = k[x,y].
\]
Here $A'$ is almost subintegrally closed in $B'$ by the observation
above, yet $A'$ fails to be  subintegrally closed in $B'$,
since $x^2,x^3\in A'$ while $x\notin A'$. Nonetheless, as shown in
Example~\ref{Exm_Iso_Not_SIC}, the canonical map
\[
\CI(k[x^2,x^3],k[x])\longrightarrow \CI(k[x^2,x^3,xy,y],k[x,y])
\]
is an isomorphism. In other words,
$\CI(A_0',B_0')\longrightarrow\CI(A',B')$
is an isomorphism, even though $A'$ is not subintegrally closed in $B'$.
\end{exm}

\section{General ring extensions}\label{Sect_GRE}
Let $A \subset C$ be an extension of $\mathbb{Q}$-algebras. In the case when the extension $A \subset C$ is subintegral, we recall the construction of a group homomorphism $\xi_{C/A} : C/A \to \CI(A, C)$, as described in \cite[Section~5]{Roberts and Singh}. For an element $c \in C$, define the $A[T]$-submodule
\[
I_{C/A}(c) := C[T] \cap A[[T]] e^{cT},
\]
where $T$ is an indeterminate. By \cite[Theorem~4.17 and Corollary~4.3]{Roberts and Singh}, this submodule $I_{C/A}(c)$ lies in $\CI(A[T], C[T])$.
Next, consider the $C$-algebra homomorphism  $C[T]\rightarrow C$ given by $T\mapsto 1$. This induces a group homomorphism
\[
\rho : \CI(A[T], C[T]) \to \CI(A, C).
\]
With this setup, the homomorphism $\xi_{C/A} : C/A \to \CI(A, C)$ is defined by
\[
\xi_{C/A}(\bar{c}) := \rho(I_{C/A}(c)),
\]
where $\bar{c}$ denotes the image of $c \in C$ in the quotient $C/A$.

\begin{lem}\cite[Theorem 2.3]{Reid Roberts Singh}\label{Iso_xi}
    If $A\subset C$ is subintegral and $\BQ\subset A$, then $\xi_{C/A}$ is an isomorphism.
\end{lem}

\begin{lem}\label{Diag_Comm}
    Let $A=A_0\oplus A_1\oplus\cdots$ and $C=C_0\oplus C_1\oplus\cdots$ be two positively graded integral domains with $A\subset C$ and $A_i\subset C_i$, $\forall i\geq 0$.  If $A\subset C$ is subintegral and $\BQ\subset A$, then the diagram

    \[
\begin{tikzcd}
C_0/A_0 \arrow[r, "\xi_{{C_0}/{A_0}}"] \arrow[d, "j"'] & \CI(A_0,C_0) \arrow[d, "{\CI(i)}"] \\
C/A\arrow[r, "\xi_{C/A}"]                         & \CI(A,C) ,                            
\end{tikzcd}
\] 
is commutative, where $j$ and $\CI(i)$ are maps induced by the inclusions $C_0\hookrightarrow C$ and $(A_0,C_0)\hookrightarrow (A,C)$ respectively.
\end{lem}
\begin{proof}
  Since the extension $A \subset C$ is subintegral and $\mathbb{Q} \subset A$, it follows from \cite[Corollary~4.18]{Roberts and Singh} that the induced extension $A_0 \subset C_0$ is also subintegral. Therefore, the above diagram commutes by \cite[Lemma~5.3]{Roberts and Singh}.
\end{proof}

\par
Let $A \subset C \subset B$ be ring extensions. Then we have the inclusion $\CI(A, C) \subset \CI(A, B)$.  
Denote by $\varphi(A, C, B)$, or simply $\varphi$, the natural map $\varphi : \CI(A, B) \longrightarrow \CI(C, B)$ defined by $\varphi(I) = CI$. The sequence
\[
1 \longrightarrow \CI(A, C) \longrightarrow \CI(A, B) \xrightarrow{\varphi} \CI(C, B)
\]
is always exact. To see this, suppose $I \in \CI(A, B)$ with $\varphi(I) = C$, i.e., $CI = C$. Then $CI^{-1} = C$ as well, implying that both $I$ and $I^{-1}$ are $A$-submodules of $C$. Hence, $I \in \CI(A, C)$.
Furthermore, by \cite[Theorem~3.3]{Singh}, the map $\varphi$ is surjective if the extension $A \subset B$ is subintegral.\\

\par
In~\cite[Theorem~2.6]{Sadhu and Singh}, Sadhu and Singh explored the relationship between the groups $\CI(A,B)$ and $\CI(A[X],B[X])$ in the case where $A$ is not subintegrally closed in $B$. Building upon their framework, we apply Theorem~\ref{Thm_Iso_SIC} to generalize their result in a natural way to the context of extensions of graded integral domains.
\begin{thm}\label{Thm_General Case_1}
   Let $A=A_0\oplus A_1\oplus\cdots$ and $B=B_0\oplus B_1\oplus\cdots$ be two positively graded integral domains with $A\subset B$ and $A_i\subset B_i$, $\forall i\geq 0$. By Proposition~\ref{Prop_SIC_closure_graded} the subintegral closure of $A$ in $B$ is given by $C={}_B^+A= \bigoplus_{i\geq 0}C_i, \ \text{with} \ C_i=C\cap B_i, \ C_0={}_{B_0}^+A_0.$
    Then,
    \begin{enumerate}
        \item 
  there exists a commutative diagram
\begin{center}
\begin{tikzcd}
1 \arrow[r] & \CI(A_0,{}_{B_0}^+A_0) \arrow[r, " "] \arrow[d, "{\CI(i)}"'] & \CI(A_0,B_0) \arrow[r, "{\varphi}"] \arrow[d, "{\CI(j)}"'] & \CI({}_{B_0}^+A_0,B_0) \arrow[r] \arrow[d, "\cong" , "\CI(l)" '] & 1 \\
1 \arrow[r] & \CI(A,{}_B^+A) \arrow[r]                                    & \CI(A,B) \arrow[r, "{\varphi '}"]                                      & \CI({}_B^+A, B) \arrow[r]                               & 1,
\end{tikzcd}
\end{center}
with exact rows and $\CI(l)$ is an isomorphism, where maps $\CI(i)$, $\CI(j)$, and $\CI(l)$ are induced by the inclusions $(A_0,{}_{B_0}^+A_0)\hookrightarrow (A,{}_B^+A)$, $(A_0,B_0)\hookrightarrow (A,B)$, and $({}_{B_0}^+A_0,B_0)\hookrightarrow ({}_B^+A,B)$ respectively. We denote $\varphi= \varphi(A_0,{}_{B_0}^+A_0,B_0)$ and $\varphi' =\varphi(A,{}_B^+A,B)$ as defined above.
 
   \item 
   If $\BQ\subset A$, then $\CI(A,{}_B^+A)\cong\CI(A_0,{}_{B_{0}}^+A_0) \bigoplus_{i\geq 1}\frac{C_i}{A_i}$ as abelian groups.
    \end{enumerate}
\end{thm}
\begin{proof}
    $(1)$ Since all maps are natural, the diagram is commutative. It is straightforward to verify that the rows are exact, except possibly for the surjectivity of the maps $\varphi$ and $\varphi'$. However, both $\varphi$ and $\varphi'$ are indeed surjective by \cite[Proposition~4.1]{Sadhu15}, upon taking $C = {}_{B_{0}}^+A_0$ and $C = {{}_B^+A}$, respectively. Since ${{}_B^+A}$ is subintegrally closed in $B$, it follows from Theorem~\ref{Thm_Iso_SIC} that the map $\CI(l)$ is an isomorphism.\\
  \par
   $(2)$ 
   Assume that $\BQ\subset A$. Then by taking $C= \bigoplus_{i\geq 0}C_i$, from  Lemma~\ref{Diag_Comm} we have the following commutative diagram 
   \[
\begin{tikzcd}
{}_{B_0}^+A_0/A_0 \arrow[r, "\xi_{{{}_{B_0}^+A_0}/{A_0}}"] \arrow[d, "j"'] & \CI(A_0,{}_{B_0}^+A_0) \arrow[d, "{\CI(i)}"] \\
{}_B^+A/A\arrow[r, "\xi_{{}_B^+A/A}"]                         & \CI(A,{}_B^+A) ,                            
\end{tikzcd}
\] 
   with both horizontal maps are isomorphisms by  Lemma~\ref{Iso_xi}. Finally, observe that
\[
\CI(A, {{}_B^+A}) \cong {{}_B^+A}/A \cong \bigoplus_{i \geq 0} \frac{C_i}{A_i} \cong\CI(A_0,{}_{B_0}^+A_0)\oplus \bigoplus_{i\geq 1}\frac{C_i}{A_i},
\]
where all isomorphisms are isomorphisms as abelian groups.
\end{proof}

\section{Some applications}\label{Appl}
 In this section, we explore the conditions under which an extension of \emph{the Rees ring} is almost subintegrally closed, illustrating an application of Theorem~\ref{Thm_Iso_ASIC}. Before proceeding, let us recall the definition of \emph{Rees ring} and related key facts.
 \par
 \medskip
Let $A\subset B$ be an extension of integral domains and let $\fa$ be
an $A$-submodule of $B$. The \emph{Rees rings} of $A$ and $B$ with
respect to $\fa$ are the graded subrings of $B[t]$ defined by
\[
    A[\fa t] := A\oplus \fa t\oplus \fa^{2}t^{2}\oplus \fa^{3}t^{3} \oplus\cdots,
 \]
and
\[
   B[\fa t] := \text{the subring of $B[t]$ generated by $B$ and $\fa t$ inside $B[t]$}
   \] 
\[
  \text{i.e.,} \quad B[\fa t]=B\oplus (B\fa) t\oplus (B\fa^2) t^{2}\oplus\cdots.
 \]
Since $\fa$ is an $A$-submodule of $B$, $A\fa^n=\fa^n$ for every $n$, so
$A[\fa t]$ is automatically a graded subring of $B[t]$ with 
$A[\fa t]_n=\fa^nt^n$. For $B[\fa t]$, a monomial of degree $n$ in the
generators $B$  and $\fa t$  has the form
$c\cdot(\fa t)^n$ for $c\in B$; hence
\[
B[\fa t] = B\oplus (B\fa) t\oplus (B\fa^2) t^{2}\oplus\cdots,
\qquad B[\fa t]_n = (B\fa^n)t^n\ (n\ge1).
\]
In particular $\fa^n\subset B\fa^n$ for every $n$, so $A[\fa t]$ is a
graded subring of $B[\fa t]$ with $A[\fa t]_i\subset B[\fa t]_i$ for
all $i\geq0$; both are positively graded integral domains, being
subrings of the domain $B[t]$.
\par
\smallskip
By Definition~\ref{Defn_ASIC_Graded}, $A[\mathfrak{a}t]$ is almost
subintegrally closed in $B[\mathfrak{a} t]$ if and only if, for every
integer $n\geq1$ and every $c\in B\fa^n$, the conditions
$c^2\in\fa^{2n}$ and $c^3\in\fa^{3n}$ force $c\in\fa^n$.

\begin{thm}\label{Thm_Equi_Rees}
Let $A\subset B$ be an extension of integral domains and let $\fa$ be
an invertible $A$-submodule of $B$. Then the following statements are
equivalent.
\begin{enumerate}
    \item $A$ is subintegrally closed in $B$.
    \item $A[\mathfrak{a}t]$ is subintegrally closed in $B[\mathfrak{a} t]$.
    \item $A[\mathfrak{a}t]$ is almost subintegrally closed in $B[\mathfrak{a} t]$.
\end{enumerate}
\end{thm}
\begin{proof}
Recall that $A[\fa t]_n=\fa^nt^n$ and $B[\fa t]_n=(B\fa^n)t^n$.

$(1)\Rightarrow(2)$. By Theorem~\ref{Thm_SIC_Criterio}, it suffices to test homogeneous elements. Let $ct^n$, with $c\in B\fa^n$, satisfy $(ct^n)^2,(ct^n)^3\in A[\fa t]$, i.e.\ $c^2\in\fa^{2n}$ and $c^3\in\fa^{3n}$. We must show $c\in\fa^n$.

If $n=0$, then $c\in B$ and $c^2,c^3\in A$, so $c\in A$ by (1). Let $n>0$ and let $y\in\fa^{-n}$. Then $cy\in B\fa^n\fa^{-n}=B$ and
\[
(cy)^2=c^2y^2\in\fa^{2n}\fa^{-2n}=A,\qquad
(cy)^3=c^3y^3\in\fa^{3n}\fa^{-3n}=A,
\]
so $cy\in A=A[\fa t]_0$ by (1). Hence $c\,\fa^{-n}\subset A$, and therefore
\[
c\in cA=c\,\fa^{-n}\fa^{n}\subset A\fa^{n}=\fa^n,
\]
that is, $ct^n\in A[\fa t]_n$.

$(2)\Rightarrow(3)$. This is immediate, since almost subintegral closedness only tests homogeneous elements of positive degree.

$(3)\Rightarrow(1)$. Let $b\in B$ with $b^2,b^3\in A$, and let $x\in\fa$. Then $(bx)t\in B[\fa t]_1$, and
\[
\bigl((bx)t\bigr)^2=b^2x^2t^2\in\fa^2t^2,\qquad
\bigl((bx)t\bigr)^3=b^3x^3t^3\in\fa^3t^3,
\]
both of which lie in $A[\fa t]$. By (3), $(bx)t\in A[\fa t]$, i.e.\ $bx\in\fa$. As $x\in\fa$ was arbitrary, $b\fa\subset\fa$, and hence
\[
b\in bA=b\,\fa\fa^{-1}\subset\fa\fa^{-1}=A.
\]
Thus $A$ is subintegrally closed in $B$.
\end{proof}

\begin{thm}\label{Thm_Rees_Iso}
     Let $A\subset B$ be an extension of integral domains and $\fa$ is an invertible $A$-submodule of $B$. Then the following statements are equivalent.

    \begin{enumerate}
        \item 
        $A$ is subintegrally closed in $B$.
        \item 
       The natural map $\CI(A,B)\rightarrow \CI(A[\mathfrak{a}t], B[\mathfrak{a}t])$ is an isomorphism.
    \end{enumerate}
\end{thm}
\begin{proof}
    By Theorem~\ref{Thm_Equi_Rees}, $A$ is subintegrally closed in $B$ if and only if  $A[\mathfrak{a}t]$ is almost subintegrally closed in $B[\mathfrak{a} t]$. Consequently, by Theorem~\ref{Thm_Iso_ASIC}, $A$ is subintegrally closed in $B$ if and only if the natural map $\CI(A,B) \to \CI(A[\mathfrak{a}t], B[\mathfrak{a} t])$ is an isomorphism.
\end{proof}

\begin{rem}
However, if $\mathfrak{a}$ is not invertible, then it is possible for
an extension $A[\mathfrak{a}t]\subset B[\fa t]$ to be an almost subintegrally closed even though $A$ is not subintegrally closed in
$B$. Equivalently, by Theorem~\ref{Thm_Iso_ASIC} the natural map
$\CI(A,B) \to \CI(A[\mathfrak{a}t], B[\mathfrak{a} t])$ may be an
isomorphism without $A$ being subintegrally closed in $B$.

\par
For example, let $R := k[x^2, x^3, xt, t]$ and $S := k[x, t]$, where
$k$ is a field. Assigning $\deg(x) = 0$ and $\deg(t) = 1$ makes $R$
and $S$ graded rings with degree-zero parts $R_0 = k[x^2, x^3]$ and
$S_0 = k[x]$. Since $x^2,x^3\in R_0$ but $x\notin R_0$, the degree-zero
part $R_0$ is not subintegrally closed in $S_0$.

\par
Let $A := k[x^2, x^3]$, $B := k[x]$, and let
$\mathfrak{a} := A + Ax$ be the $A$-submodule of $B$
generated by $1$ and $x$. In fact here $\fa= k[x]= B$.
This immediately explains $\mathfrak a$ cannot be invertible $A$-submodule of $B$.
\par
Observe that $R$ is the Rees ring $A[\mathfrak{a}t]$ and $S$ is the
Rees ring $B[\mathfrak{a}t]$: since $\mathfrak a=B$, we have
$\mathfrak a^n=B$ for every $n\geq1$, so
\[
A[\mathfrak a t]_n = \mathfrak{a}^nt^n = Bt^n = R_n,\qquad
B[\mathfrak a t]_n = (B\mathfrak{a}^n)t^n = Bt^n = S_n \qquad (n\geq 1),
\]
matching the graded pieces of $R$ and $S$. In particular, $R$ and $S$ agree in every positive
degree, and only differ in degree $0$.
Consequently, for every homogeneous $x\in S$ of degree $n>0$, we automatically have $x\in S_n=R_n\subset R$. Therefore, $R$ is trivially  almost subintegrally closed in $S$.
\par
Thus we have an extension of Rees rings $A[\mathfrak{a}t]\subset
B[\mathfrak{a}t]$ in which $A[\mathfrak{a}t]$ is almost subintegrally
closed in $B[\mathfrak{a}t]$. By
Theorem~\ref{Thm_Iso_ASIC}, the natural map $\CI(A, B) \longrightarrow \CI(A[\mathfrak{a}t], B[\mathfrak{a}t])$
is therefore an isomorphism, despite $A$ not being subintegrally
closed in $B$.
\end{rem}

\section*{Acknowledgments}
 Md Abu Raihan acknowledges the financial support (file no. 09/081(1388)/2019-EMR-I) of the Council of Scientific and Industrial Research (C.S.I.R.), Government of India. H.~P. Sarwar would like to thank N.B.H.M., Government of India, DAE for the project (Project Code: HCG) and S.E.R.B, DST, India for the project SRG/2020/000272. 


\end{document}